\documentclass[11pt]{article}
\usepackage{cite}
\usepackage{mathrsfs}
\usepackage{amsfonts}
\usepackage{amsmath}
\usepackage{amsfonts,amssymb,color}
\usepackage{dsfont}
\usepackage{curves}
\usepackage{mathrsfs}
\usepackage{pifont}
\usepackage{amssymb}
\usepackage{latexsym,amsmath,amssymb,amsfonts,epsfig,graphicx,cite,psfrag}
\usepackage{eepic,color,colordvi,amscd}
\usepackage{hyperref}

\usepackage{enumitem}
\newtheorem{theorem}{Theorem}[section]

\newtheorem{lemma}{Lemma}[section]
\newtheorem{corollary}{Corollary}[section]

\newtheorem{problem}{Problem}[section]

\newcommand{\qedsquare}{\rule{0.5em}{0.809em}}

\newcommand{\qed}{\hfill\qedsquare}

\newif\ifqedplaced

\newcommand{\qedhere}{%
    \unskip\nobreak\hfill\qedsquare
    \global\qedplacedtrue
}

\newenvironment{proof}{
    \global\qedplacedfalse
    \noindent {\it Proof.}\rm
}{
    \ifqedplaced
    \else
        \mbox{}\qed
    \fi
    \par
}

\def\a{a_n}
\def\b{b_n}
\def\gm{c_n}

\begin{document}
	
\title{$(P_1+P_5,K_n-e)$-free graphs are near optimal colorable}
	
	\author{Yuting Zhao\footnote{Email: 250902033@njnu.edu.cn }, \;Miaoxia Zhuang\footnote{Corresponding author: 19mxzhuang@alumni.stu.edu.cn. }\\\\
		\small Institute of Mathematics, School of Mathematical Sciences\\
		\small Nanjing Normal University, 1 Wenyuan Road,  Nanjing, 210023,  China}
	\date{}

\maketitle

\begin{abstract}
Let $P_n$ and $K_n$ denote the path and complete graph on $n$ vertices, respectively. Let $P_1+P_5$ be the disjoint union of $P_1$ and $P_5$, and let $K_n-e$ be the graph obtained from $K_n$ by removing an edge. A class of graphs $\mathcal{G}$ is near optimal colorable if there is a constant positive integer $c$ such that every graph $G\in \mathcal{G}$ satisfies $\chi(G)\leq\max \{c,\omega(G)\}$. In this paper, we prove that $(P_1+P_5,K_n-e)$-free graphs are near optimal colorable. This result partially answers the question of Ju and Huang [Theoret. Comput. Sci. 993 (2024), 114465]. Moreover, building on the work of Ju and Huang [Discrete Appl. Math. 367 (2025), 1–7], we show that, for every fixed integer $n\geq4$ and every graph $H$ with $|V(H)|\leq5$, the class of $(H,K_n-e)$-free graphs is near optimal colorable if and only if $H$ is a linear forest.


	\begin{flushleft}
		{\em Key words and phrases:} near optimal colorability,  chromatic number, clique number\\
		{\em AMS 2000 Subject Classifications:}  05C15, 05C75\\
	\end{flushleft}
	
\end{abstract}

\section{Introduction}
All graphs considered in this paper are finite and simple. Let $G$ be a graph, $v\in V(G)$, and let $X$ and $Y$ be two disjoint subsets of $V(G)$. As usual, we use $N_G(v)$ to denote the set of neighbors of $v$ in $G$, and let $N_G(X)=(\cup_{x\in X}N_G(x))\setminus X$. We say that $v$ is {\em complete} to $X$ if $X\subseteq N_G(v)$, and say that $v$ is {\em anticomplete} to $X$ if $X\cap N_G(v)=\emptyset$. We say that $X$ is {\em complete} (resp. {\em anticomplete}) to $Y$ if each vertex of X is complete (resp. anticomplete) to $Y$. We use $G[X]$ to denote the subgraph of $G$ induced by $X$ and $G-X$ to denote $G[V(G)-X]$. A {\em clique} (resp. {\em independent set}) in $G$ is a set of pairwise adjacent (resp. nonadjacent) vertices. The {\em clique number} (resp. {\em independence number}) of $G$, denoted by $\omega(G)$ (resp. $\alpha(G)$), is the maximum size of cliques (resp. independent sets) in $G$. For any $A, B\subseteq V(G)$, we let $N_A(B)=A\cap N_G(B)$, and write $x\sim y$ (resp. $x\not\sim y$) if $xy\in E(G)$ (resp. $xy\not\in E(G)$).  We use $[A,B]$ to denote the set of edges with one end in A and the other in B. For vertex-disjoint graphs $G$ and $H$, we write $G+H$ for their
disjoint union and $G\vee H$ for their join. For positive integers $k$ and $t$, let $kP_t$ denote the disjoint union of $k$ copies of the path $P_t$ on $t$ vertices. A graph is called a linear forest if each of its connected components is a path

We say that $G$ {\em induces} $H$ if $G$ has an induced subgraph isomorphic to $H$, and say that $G$ is {\em $H$-free} otherwise. Analogously, for a family $\mathcal{H}$ of graphs, we say that $G$ is {\em$\mathcal{H}$-free} if $G$ induces no member of $\mathcal{H}$. A clique $X$ of a connected graph $G$ is called a {\em clique cutset} if $G-X$ is disconnected. A clique $X$ in a graph $G$ is a {\em maximal clique }if every vertex in \(V(G)\setminus X\) has a nonneighbor in \(X\). 

For a positive integer $k$, we say that $G$ is {\em $k$-colorable} if there is a mapping $\phi$ from $V(G)$ to $\{1,2,...,k\}$ such that $\phi(u)\neq \phi(v)$ whenever $u\sim v$. The {\em chromatic number}  $\chi(G)$ of $G$ is the smallest integer $k$ such that $G$ is $k$-colorable. A hereditary class $\mathcal{G}$ of graphs is {\em $\chi$-bounded }\cite{Gyarfas} if there exists a function $f\colon\mathbb{N}\to\mathbb{N}$ such that $\chi(G)\leq f(\omega(G))$ for every $G\in\mathcal{G}$. Such a function $f$ is called a {\em $\chi$-binding function} for $\mathcal{G}$. 

%

Computing the chromatic number is NP-hard in general \cite{Karp1972}. For every graph $G$, the Lov\'asz theta function satisfies $\omega(G)\leq\vartheta(\overline{G})\leq\chi(G)$ and can be approximated in polynomial time. For perfect graphs, the bounds coincide, so $\chi(G)$ can be computed in polynomial time~\cite{GroetschelLovaszSchrijver1981}. To extend this approach,  Ju and  Huang  introduced {\em near optimal colorability}. If there is a constant positive integer $c$ such that every graph $G\in \mathcal{G}$ satisfies $\chi(G)\leq\max \{c,\omega(G)\}$, then $\mathcal{G}$ is {\em near optimal colorable}.  If $\vartheta(\overline{G})\geq c$, then $\chi(G)=\vartheta(\overline{G})$. Otherwise, $\omega(G)\leq\vartheta(\overline{G})<c$, so $\chi(G)\leq c$. In this case, determining $\chi(G)$ reduces to testing $k$-colorability for $k=1,\ldots,c-1$~\cite{JuHuang2024}. This reduction raises the question: when are hereditary graph classes near optimal colorable?

Randerath and Schiermeyer \cite{RanderathSchiermeyer2004} proved that $H$-free graphs are linearly $\chi$-bounded if and only if $H$ is an induced subgraph of $P_4$. Using this result,  Ju and  Huang \cite{JuHuang2024} deduced that the same condition characterizes near optimal colorability for $H$-free graphs. Then they considered the corresponding problem for two forbidden induced subgraphs and obtained an almost complete characterization.   

\begin{theorem}\label{linear forest}{\em\cite{JuHuang2024}}
If neither $H_1$ nor $H_2$ is an induced subgraph of $P_4$, then the following holds:
  \begin{enumerate}
    \item[{\em(1)}] $(H_1,H_2)$-free graphs are near optimal colorable only if one of the two forbidden graphs is a forest and the other is one of the following
\[
\begin{array}{@{}l@{\qquad}l@{}}
P_4\vee K_t\ (t\geq 1), & (K_2+K_1)\vee K_t\ (t\geq 1),\\
K_n-e\ (n\geq 4),       & K_n\ (n\geq 3).
\end{array}
\]
    \item [{\em(2)}]If $H_2=P_4\vee K_t$( $t\geq 1$) or $H_2=(K_2+K_1)\vee K_t$ ( $t\geq 2$), then $(H_1,H_2)$-free graphs are near optimal colorable if and only if $H_1\cong 2P_2$.
  \end{enumerate}
  
\end{theorem}

Their work reduced the remaining cases to  $(H,K_n)$-free graphs  ($n\geq 3$) and $(H,K_n-e)$-free graphs ($n\geq 4$), where $H$ is a forest. In the first case, fix a forest $H$. Then $(H,K_n)$-free graphs are near optimal colorable for every integer $n\ge 3$ if and only if $H$-free graphs are $\chi$-bounded. The Gy\'arf\'as--Sumner conjecture asserts that this $\chi$-boundedness holds for every forest $H$ \cite{Gyarfas1975,Sumner}. In the second case, near optimal colorability requires $\chi(G)=\omega(G)$ whenever $\omega(G)$ is sufficiently large.  Ju and  Huang \cite{JuHuang2024} proved that $(2P_2,K_n-e)$-free graphs are near optimal colorable for every $n\geq 4$.
Together with the result for induced subgraphs of $P_4$, this covers all forests $H$ with $\alpha(H)\leq 2$. They therefore posed the following problem.

\begin{problem}{\em\cite{JuHuang2024}}\label{problem}
Decide whether the family of $(H, K_n-e)$-free graphs is near optimal colorable when  $n\ge4$ and $H$ is a forest with independence number at least 3.
\end{problem}

 In \cite{HKn-e},   Ju and  Huang established several cases of Problem \ref{problem}, including the following cases.
\begin{theorem}{\em \cite{HKn-e}}\label{HKn-e}
Let $\mathcal{G}$ be the family of $(H,K_n-e)$-free graphs with
$n\ge 4$. Then
\begin{enumerate}
  \item [$(1)$] if $H$ is an induced subgraph of $mP_1+P_2$ for any $m$, then $\mathcal{G}$ is near optimal colorable.
\item [$(2)$] if $H$ is an induced subgraph of $P_5$, then $\mathcal{G}$ is near optimal colorable.
    \item[$(3)$] if $H$ is an induced subgraph of $P_3+P_2$, then $\mathcal{G}$ is near optimal colorable.
    \item[$(4)$] if $H$ contains an induced claw, then $\mathcal{G}$ is not near optimal colorable.
\end{enumerate}
\end{theorem}

Then  Ju and  Huang posed the unsolved cases as the following problem:
\begin{problem}{\em\cite{HKn-e}}\label{pro2}
  Decide whether the family of $(H,K_n-e)$-free graphs is near optimal colorable, when $n\ge4$ and $H$ is a linear forest which is not an induced subgraph of $P_5$, $P_3+P_2$ or $mP_1+P_2$ for any $m$.
\end{problem}

Near optimal colorability has been established for $(P_6,K_4-e)$-free graphs \cite{P6} and
$(F,K_4-e)$-free graphs with $F\in\{P_1+2P_2,\,2P_1+P_3,\,3P_1+P_2\}$ \cite{F}. For $(P_2+P_4,K_4-e)$-free graphs $G$ with $\omega(G)\geq3$, the bound $\chi(G)\leq\max\{6,\omega(G)\}$ is also known \cite{P2+P4}. We resolve the case $H=P_1+P_5$ of Problem \ref{pro2} for every fixed
integer $n\geq4$. Our main result is the following theorem.
\begin{theorem}\label{Th}
  $(P_1+P_5,K_n-e)$-free graphs($n\geq4$) are near optimal colorable.
\end{theorem}

 Ju and  Huang \cite{HKn-e} proved that $(H,K_n-e)$-free graphs ($n\geq 4$, $|V(H)|\leq 4$) are near optimal colorable if and only if $H$ is a linear forest. Combining their results with our main theorem, we extend this characterization to graphs on at most five vertices.

\begin{corollary}\label{cor}
 $(H,K_n-e)$-free graphs ($n\geq 4$, $|V(H)|\leq 5$) are near optimal colorable if and only if $H$ is a linear forest.
\end{corollary}


\section{Proof of Theorem \ref{Th}}
Let $G$ be a $(P_1+P_5,K_n-e)$-free graph, by Theorem \ref{HKn-e}(2), we may assume that $G$ contains a $P_5$. Moreover, we may assume that $G$ is connected and has no clique cutset. Indeed, a minimal counterexample must have this property. Otherwise, we can split $G$ into smaller subgraphs, color them optimally, and combine these colorings, which gives a contradiction. We use Theorem \ref{HKn-e} and the following lemmas to prove our main result.

\begin{lemma}{\em\cite{JuHuang2024}}\label{{c,omegaG}}
Let $\mathcal{G}$ be a $\chi$-bounded graph family. Then $\mathcal{G}$ is near optimal colorable if and only if there exists a constant $c$ such that every graph $G\in\mathcal{G}$ with $\omega(G)\geq c$ satisfies $\chi(G)=\omega(G).$
\end{lemma}

\begin{lemma}\label{n-3}
  If $Q_1, Q_2$ are distinct maximal cliques, then 
      \begin{enumerate}
        \item [$(1)$]$ \forall x\notin Q_1, |N_{Q_1}(x)|\leq n-3;$ 
        \item [$(2)$] $|Q_1\cap Q_2|\leq n-3$.
      \end{enumerate}
  
\end{lemma}

\begin{proof}
  (1): If $|Q_1| \leq n-2,$ then by the maximality of $Q_1$, every vertex $x\notin Q_1$ has a nonneighbor in $Q_1$. Hence we have $|N_{Q_1}(x)|\leq|Q_1|-1\leq n-3$.  If  $|Q_1| \geq n-1,$ then by the maximality of $Q_1$, there is a $q_0\in Q_1$, such that  $x\not\sim q_0$. Now suppose to the contrary that $q_1,q_2,\cdots, q_{n-2}\in N_{Q_1}(x)$, then $\{q_0, q_1,q_2,\cdots, q_{n-2}\}\subseteq Q_1 $ is a clique. Hence $\{x,q_0, q_1,q_2,\cdots, q_{n-2}\}$  induces a $K_n-e$, which is  a contradiction. 
  
  (2): Since $Q_1, Q_2$ are distinct maximal cliques, then there exists an $x\in Q_1\setminus Q_2$. Thus we have $Q_1\cap Q_2\subseteq N_{Q_2}(x)$. Since $x\notin Q_2$, it follows from (1) that  $|N_{Q_2}(x)| \leq n-3$. Hence, we have $|Q_1\cap Q_2|\leq |N_{Q_2}(x)| \leq n-3$.
\end{proof}

\begin{lemma}\label{P5capQ}
  Let $P$ be an induced $P_5$ in $G$ and let $Q$ be a maximal clique with $|Q|\geq 5n-14$, then $P\cap Q\neq\emptyset.$
\end{lemma}

\begin{proof}
  Suppose to the contrary that $P\cap Q=\emptyset$, then we have $x\notin Q$ for any $ x\in P$. Then it follows from Lemma \ref{n-3} that $|N_Q(x)|\leq n-3$ for any $ x\in P$. Hence, $|N_Q(P)|\leq \sum_{x\in P}|N_Q(x)|\leq 5n-15$. Since  $|Q|\geq 5n-14$, then there exists a $q\in Q$, such that $q$ is anticomplete to  $P$. Then $\{q\}\cup P$ induces a $P_1+P_5$,  which is a contradiction.
\end{proof}

\begin{lemma}\label{ellQ}
    If  $Q$ is a clique with $|Q|=n-3$, then $Q$ belongs to at most two maximal cliques with at least $5n-14$ vertices.
\end{lemma}

\begin{proof}
 Suppose that $Q_1, Q_2\cdots Q_h $ are all the maximal cliques that contain $Q$ and have at least $5n-14$ vertices. For each $i\in [h]$, let $R_i=Q_i\setminus Q$. Since $|Q|= n-3$ and $Q\subseteq Q_i\cap Q_j  $ for all $i\neq j$, it follows from Lemma  \ref{n-3} that $R_i\cap R_j=\emptyset$ and $[R_i, R_j]=\emptyset$. 
 
 Since $G$ has no clique cutset, we have $G-Q$ is connected. Hence, taking the shortest path that connects distinct $R_i$'s in $G-Q$, say $P'=u_1u_2\cdots u_k$. Since $R_i\cap R_j=\emptyset$ and $[R_i, R_j]=\emptyset$, we have $k\geq 3$. Since $P'$ is the shortest path that connects distinct $R_i$'s in $G-Q$, we have $u_2,\cdots,u_{k-1}\notin Q_i$ for any $i$. 
 
 Without loss of generality, we may assume that $u_1\in R_1, u_k\in R_2.$ Since $u_2\notin Q_1$, it follows from Lemma \ref{n-3} that $|N_{Q_1}(u_2)|\leq n-3$. Then since $|R_1|=|Q_1\setminus Q|\geq (5n-14)-(n-3)=4n-11>n-3\geq |N_{Q_1}(u_2)|,$ there exists a $u_0\in R_1$, such that $u_0\not\sim u_2.$ By the minimality of $P'$, $u_0\not\sim u_3,\cdots,u_k.$ Similarly, since $|N_{Q_2}(u_{k-1})|\leq n-3$ and $|R_2|=|Q_2\setminus Q|\geq (5n-14)-(n-3)=4n-11$, there exists a $u_{k+1}\in R_2$, such that $u_{k+1}\not\sim u_{k-1}$. And by the minimality of $P'$,we have $u_{k+1}\not\sim u_0, u_1,\cdots,u_{k-2}$. Hence, $|\{u_0, u_{k+1}\}\cup P'|= k+2\geq5$ and we have $\{u_0, u_{k+1}\}\cup P'$ induces a $P_5$, say $P''$. 
 
 Since for any $i\in[h]$, we have $|Q_i|\geq 5n-14$, it follows from Lemma \ref{P5capQ} that $P''\cap Q_i\neq \emptyset$. Then since $P''\subseteq \{u_0, u_{k+1}\}\cup P'$, we have $(\{u_0, u_{k+1}\}\cup P')\cap Q_i\neq \emptyset$ for any $i\in [h]$. Now consider the vertices in $P''\subseteq \{u_0, u_{k+1}\}\cup P'$. Since $P'$ is the shortest path that connects distinct $R_i$'s in $G-Q$, we have $u_2,\cdots,u_{k-1}\notin Q_i$ for any $i$, which means $u_2,\cdots,u_{k-1}\notin P''\cap Q_i$. Clearly $u_0,u_1\in R_1$ and $u_k, u_{k+1}\in R_2.$ Since $R_i\cap R_j=\emptyset$ for all $i\neq j$, we have $u_0,u_1, u_k, u_{k+1}\notin R_i, i\geq 3.$ Thus, we have $u_0,u_1, u_k, u_{k+1}\notin P''\cap Q_i $ when $ i\geq 3.$  If $h\geq 3$, then there are no vertices in $P''\cap Q_i$ for $i\geq 3$, which is a contradiction. Hence, $h\leq2$.
\end{proof}


\begin{lemma}\label{G-QP5}
  Let $Q\subseteq Q_1\cap Q_2,$ where  $Q_i$  is maximal clique with $|Q_i|\geq 5n-14$. If $V(G)-(Q_1\cup Q_2)\neq\emptyset$, then $G-Q$ contains a $P_5.$
\end{lemma}

\begin{proof}
  Since $G-(Q_1\cap Q_2)\subseteq G-Q$, it suffices to prove that $G-(Q_1\cap Q_2)$ contains a $P_5$. Let $A$ be a component of $G-(Q_1\cup Q_2)$, then $N_G(A)\subseteq Q_1\cup Q_2$. Since $G$ has no clique cutset, we have $N_G(A)$ is not a clique, and hence there exists $u_1,u_k\in N_G(A)$, such that $u_1\not\sim u_k$. Since $u_1\not\sim u_k$, we have $u_1, u_k\notin Q_1\cap Q_2$. Without loss of generality, we may assume that $u_1\in Q_1\setminus Q_2, u_k\in Q_2\setminus Q_1.$ Let $P'$ be the shortest $u_1u_k$ path whose internal vertices lie in $A$, say $P'= u_1u_2 \cdots u_k$. Since $u_1\not\sim u_k$, we have $k\geq 3$. Since $G$ is $(P_1+P_5,K_n-e)$-free, and hence $P_7$-free, it follows that $k\leq 6$. 

 If $5\leq k\leq 6$, then $P'$ induces a $P_5$ and we are done.
 If $3\leq k\leq 4$, then we have $u_i\notin Q_1$ for any $2\leq i\leq k$ . Thus by Lemma \ref{n-3}, we have $\sum_{i=2}^{k}|N_{Q_1}(u_i)|\leq (k-1)(n-3)\leq 3(n-3)$ . Since $|Q_1|\geq 5n-14>3n-9$, there exists a $u_0\in Q_1\setminus Q_2$, such that $u_0\not\sim u_2,\cdots,u_k.$ Similarly, 
 $u_i\notin Q_2$ for any $0\leq i\leq k-1$. And then we have $\sum_{i=0}^{k-1}|N_{Q_2}(u_i)|\leq k(n-3)\leq 4(n-3).$ Since $|Q_2|\geq 5n-14>4n-12$, then there exists a $u_{k+1}\in Q_2\setminus Q_1$, such that $u_{k+1}\not\sim u_0,\cdots,u_{k-1}.$ Thus $\{u_0, u_{k+1}\}\cup P'$ induces a $P_5,$ and we are done.\qedhere

  \end{proof}

\begin{lemma}\label{25n-3}
  $G$ has at most $2\cdot 5^{n-3}$ maximal cliques with at least $5n-14$ vertices.
\end{lemma}

\begin{proof}
  Let $\ell$ denote the number of maximal cliques with at least $5n-14$ vertices, and $\ell(u_1,\cdots,u_k)$ denote the number of such cliques containing $u_1,\cdots,u_k$. Let $P=p_1p_2p_3p_4p_5$ be an induced $P_5$ in $G$ .  It follows from Lemma \ref{P5capQ} that every maximal clique with at least $5n-14$ vertices intersects $P$,  and then we can count these cliques according to the vertices $p_i$ they contain. Thus we have $\ell\leq \sum_{i=1}^{5}\ell(p_i)\leq 5\max_{i}\ell(p_i)$. 
  
 If $\ell(p_i)\leq 2$ for any $i\in [5],$ then $\ell\leq 10\leq 2\cdot 5^{n-3}$ and we are done.
 If $\ell(p_i)\geq 3$ for some $i\in [5]$, say $Q_1,Q_2,Q_3,$ then we have $V(G)-(Q_1\cup Q_2)\neq\emptyset$, and it follows from Lemma \ref{G-QP5} that $G-\{p_i\}$ induces a $P_5$, say $P^1=p_1^1p_2^1p_3^1p_4^1p_5^1$. By Lemma \ref{P5capQ} , every maximal cliques with at least $5n-14$ vertices intersects $P^1$. Hence $\ell(p_i)\leq \sum_{i_1=1}^{5}\ell(p_i,p_{i_1}^1)\leq 5\max_{i_1}\ell(p_i,p_{i_1}^1)$.

  We can repeat the above process as long as an induced $P_5$ exists.  But by Lemma \ref{ellQ}, $\ell(Q)\leq2$ when $|Q|=n-3$, this process can be repeated at most $n-3$ times, and thus we have 
  \begin{align*}
    \ell & \leq 5\max_{i}\ell(p_i) \\
     & \leq 5^2\max_{i_1}\ell(p_i,p_{i_1}^1) \\
     & \leq \cdots \\
     & \leq 5^{n-3}\max_{i_{n-4}}\ell(p_i,p_{i_1}^1,p_{i_2}^2,\cdots,p_{i_{n-4}}^{n-4}) \\
     & \leq 5^{n-3}\cdot 2.\tag*{\rule{0.5em}{0.809em}}
  \end{align*}
  \global\qedplacedtrue
 \end{proof}
 
   \,


\noindent\textbf{Proof of Theorem \ref{Th}}:\   
Let $G$ be a $(P_1+P_5,K_n-e)$-free graph. By Theorem \ref{HKn-e}, there exist positive integers $\a$ and $\b$ such that
\begin{align*}
\chi(G) &\leq \max\{\a,\omega(G)\}, \text{for every $(2\cdot 5^{n-3}P_1+P_2,K_n-e)$-free graph $G$},\\
\chi(G) &\leq \max\{\b,\omega(G)\}, \text{for every $(P_5,K_n-e)$-free graph $G$}.
\end{align*}
For simplicity, define $\gm=\max\{\b,5n-15\}$.

  Since $G$ is $(P_1+P_5,K_n-e)$-free, and hence $P_7$-free, it follows that $G$ is $\chi$-bounded. Thus, by Lemma \ref{{c,omegaG}}, it suffices to prove that $\chi(G)=\omega(G)$ when $\omega(G)\geq\max\{\a,\gm\big(2\cdot 5^{n-3}(n-3)+1\big)\}$.
  
  Let $Q_1,Q_2,\cdots,Q_{\ell}$ denote all maximal cliques of size at least $5n-14,$ where $\ell\leq 2\cdot 5^{n-3}$ by Lemma \ref{25n-3}. Define $Q=\cup_{i=1}^{\ell}Q_i$. Since $Q$ is the union of $\ell$ maximal cliques, we have $\alpha (G[Q])\leq \ell\leq 2\cdot 5^{n-3}$. Therefore, we have $G[Q]$ is $(2\cdot 5^{n-3}+1)P_1$-free, and thus $G[Q]$ is $(2\cdot 5^{n-3}P_1+P_2)$-free. Since $\omega(G[Q])=\omega(G)\geq \a$, it follows from Theorem \ref{HKn-e} that $\chi(G[Q])=\omega(G[Q])=\omega(G)$. 
  
  We now prove that an $\omega(G)$-coloring of $G[Q]$ can be extended to $\omega(G)$-coloring of $G.$ Let $R=V(G)\setminus Q$. By the definition of $Q$, we have  $\omega(G[R])\leq 5n-15$. By Lemma \ref{P5capQ}, every $P_5$ in $G$ intersects $Q$, thus we have $G[R]$ is $(P_5, K_n-e)$-free. Hence, it follows from Theorem \ref{HKn-e} that $\chi(G[R])\leq \max\{\b,\omega(G[R])\}\leq\max\{\b,5n-15\}=\gm$, which means that $G[R]$ can be partitioned into independent sets, say $R_1, \cdots, R_s$ where $s\leq \gm$. Since $|N_{Q_j}(x)|\leq n-3 $ for any $x\in R_i$, we have $|N_Q(x)|\leq \ell(n-3)\leq 2\cdot 5^{n-3}(n-3)$. Hence, we can color $R_i$ with $2\cdot 5^{n-3}(n-3)+1$ colors chosen from $\omega(G)$ colors. Then ,by using pairwise disjoint color sets for different $i$,  we can color $R$ with $\gm(2\cdot 5^{n-3}(n-3)+1)$ colors. Since $\omega(G)\geq \gm(2\cdot 5^{n-3}(n-3)+1)$, we can extend $\omega(G)$-coloring of $G[Q]$ to $G$ and we are done. \qed
  \\
  
\noindent\textbf{Proof of Corollary \ref{cor}}:\  
The case $|V(H)|\leq 4$ has been proved by Ju and Huang \cite{HKn-e}, so we may assume that $|V(H)|=5$.

For necessity, suppose that  $(H,K_n-e)$-free graphs are near optimal colorable. Since neither $H$ nor $K_n-e$ is an induced subgraph of $P_4$, it follows from Theorem \ref{linear forest}(1) that at least one of them is a forest. Thus we have that $H$ must be a forest.  Moreover, it follows from Theorem \ref{HKn-e}(4) that $H$ contains no induced claw. Hence $H$ is a linear forest.

For sufficiency, by Theorem \ref{HKn-e}(1)--(3), the cases
$$P_5,\quad P_3+P_2,\quad 3P_1+P_2,\quad 5P_1$$
are covered.
Each of the remaining three graphs
$$P_1+P_4,\quad 2P_1+P_3,\quad P_1+2P_2$$
is an induced subgraph of $P_1+P_5$, so the corollary holds.\qed

\end{document}